\documentclass[11pt,a4paper]{article}
\usepackage[T1]{fontenc}
\usepackage[utf8]{inputenc}
\usepackage{lmodern}
\usepackage[a4paper,margin=25mm]{geometry}
\usepackage{amsmath,amssymb,amsthm,mathtools}
\usepackage{microtype}
\usepackage{xcolor}
\usepackage[unicode,colorlinks=true,linkcolor=blue!45!black,citecolor=blue!45!black,urlcolor=blue!45!black,breaklinks=true]{hyperref}
\hypersetup{pdftitle={On Kohnen's period conjecture},pdfauthor={Seokho Jin},pdfsubject={A deduction from announced period and odd-zeta statements}}
\newtheorem{theorem}{Theorem}[section]
\newtheorem{proposition}[theorem]{Proposition}
\newtheorem{lemma}[theorem]{Lemma}
\newtheorem{corollary}[theorem]{Corollary}
\theoremstyle{definition}
\newtheorem{assumption}[theorem]{Hypothesis}
\newtheorem{remark}[theorem]{Remark}

\newcommand{\A}{\overline{\mathbb Q}}
\newcommand{\C}{\mathbb C}
\newcommand{\Z}{\mathbb Z}

\numberwithin{equation}{section}
\title{On Kohnen's period conjecture}
\author{Seokho Jin}
\date{}

\begin{document}
\maketitle

\begin{abstract}
We deduce Kohnen's period conjecture for $\mathrm{SL}_2(\mathbb Z)$ from two
statements announced in preprints by OpenAI. We take both statements as
hypotheses. Let $f$ be a cusp form of even weight $k\ge4$ with algebraic
Fourier coefficients. The first hypothesis concerns algebraic relations among
periods. It implies that $f=0$ if all the even periods of $f$ are algebraic or
if all the odd periods are algebraic. For even periods the same conclusion
holds for arbitrary modular forms with algebraic Fourier coefficients, using in
addition the transcendence of $\zeta(k-1)/\pi^{k-1}$. We obtain the cuspidal
assertion by applying the first hypothesis to the parabolic cohomology of the
modular curve after a Tate twist by $k-1$.
\end{abstract}



\section{Introduction}
\label{sec:introduction}

For a cusp form $f$ of even weight $k\ge4$ on $\mathrm{SL}_2(\mathbb Z)$, the
integrals
\[
 \int_0^{i\infty} f(z)z^j\,dz,\qquad 0\le j\le k-2,
\]
give the critical values of the $L$-function of $f$ up to explicit factors. We
call a period even or odd according to the parity of $j$. Kohnen \cite{Kohnen}
conjectured that a cusp form with algebraic Fourier coefficients vanishes if
all its even periods or all its odd periods are algebraic. For the even periods
he made the same conjecture for all modular forms, with the periods defined by
analytic continuation.

For a normalized cuspidal Hecke eigenform, Manin's theorem gives algebraic
ratios between nonzero periods of the same parity \cite[Remark~5.1]{GMR}. These
ratios are unchanged if one multiplies all periods of that parity by the same
nonzero constant. They therefore do not determine whether any one of the
nonzero periods is algebraic.

We use the assertion of \cite[Theorem~7.3]{OAIorbit} for the parabolic
cohomology attached to cusp forms of weight $k$. A Tate twist by $k-1$ removes
the common factor $(2\pi i)^{k-1}$ in the comparison formula. Complex
conjugation on the modular curve induces an involution on Betti cohomology. Its
two eigenspaces correspond to the even and odd parts of the period polynomial,
whose coefficients are the periods multiplied by signed binomial coefficients.
The cohomology class of a cusp form determines the even part only modulo a
line. The even period polynomial of the Eisenstein series lies on that line.

Martin and Royer \cite[\S16, Conjecture~109 and Corollary~110]{MartinRoyer} and
Gun, Murty and Rath \cite[\S1]{GMR} explain the consequence of Kohnen's
conjecture for Hecke eigenforms. For the description of parabolic cohomology by
period polynomials, see \cite[Theorem~2.1]{PasolPopa}. Brown discusses the
weight grading of motivic periods \cite[\S3.7]{BrownMotivic} and derives
consequences of Grothendieck's period conjecture for certain mock modular forms
\cite[\S1.3]{Brown2018}. Here we show that the affine-linear case of
\cite[Theorem~7.3]{OAIorbit} suffices for cusp forms. We assume the results of
\cite{OAIzeta} and \cite{OAIorbit} in the forms stated in
Section~\ref{sec:periodinput}.

\subsection{The statement}\label{sec:statement}

Fix an embedding $\A\subset\C$. Let $k\ge4$ be even, put $n=k-2$, and write
\[
 \Gamma=\mathrm{SL}_2(\Z).
\]
Let $M_k$ and $S_k$ be the spaces of modular forms and cusp forms of weight $k$ on $\Gamma$.
Write $q=e^{2\pi iz}$. We use the superscript $\infty$ for the condition that
the Fourier coefficients at the cusp $\infty$ are algebraic. Thus
\[
 M_k^\infty(\A)=M_k\cap\A[[q]],\qquad
 S_k^\infty(\A)=S_k\cap\A[[q]].
\]
For $f(z)=\sum_{m\ge0}a_m(f)q^m\in M_k$, write $L(f,s)$ for the meromorphic
continuation of $\sum_{m\ge1}a_m(f)m^{-s}$, initially defined for
$\operatorname{Re}s>k$. For a cusp form $f$, define its periods and period
polynomial by
\begin{align}
 r_j(f)&=\int_0^{i\infty}f(z)z^j\,dz
 =\frac{i^{j+1}j!}{(2\pi)^{j+1}}L(f,j+1),
 \qquad 0\le j\le n,\label{eq:mellin}\\
 r_f(X,Y)&=\int_0^{i\infty}f(z)(X-zY)^n\,dz.\label{eq:periodpoly}
\end{align}
The even and odd parts are
\[
 r_f^\pm(X,Y)=\frac{r_f(X,Y)\pm r_f(X,-Y)}2.
\]
The coefficient of $X^{n-j}Y^j$ in $r_f$ is $(-1)^j\binom nj r_j(f)$. Thus
$r_f^+$ contains the terms with $j$ even and $r_f^-$ those with $j$ odd.

For $f\in M_k$, define $r_j(f)$ by the right-hand side of \eqref{eq:mellin}.
These values are finite. Indeed, subtracting a multiple of the Eisenstein
series gives a cusp form. For the cusp form use the Mellin integral, and for
the Eisenstein series use \eqref{eq:LE} and the cancellation at $s=1$ in
Section~\ref{sec:eisenstein}.
We set
\[
 r_f^+(X,Y)=\sum_{\substack{0\le j\le n\\j\ \mathrm{even}}}\binom nj r_j(f)X^{n-j}Y^j.
\]
Since $n$ is even, $r_f^+(X,1)$ is the even part of the regularized period
function in \cite[\S2, (9)]{Zagier}. The two additional terms have odd
exponents $k-1$ and $-1$.

\begin{theorem}[Kohnen's conjecture under the announced inputs]\label{thm:main}
Assume hypotheses O and Z of Section~\ref{sec:periodinput}, with O required
only for the nonzero cuspidal systems constructed in
Section~\ref{sec:modularsystem}. Then, for every even $k\ge4$,
\begin{align}
 \{f\in M_k^\infty(\A):r_f^+\in\A[X,Y]\}&=\{0\},\label{eq:mainplus}\\
 \{f\in S_k^\infty(\A):r_f^-\in\A[X,Y]\}&=\{0\}.\label{eq:mainminus}
\end{align}
Hypothesis O alone gives both assertions for cusp forms. At a fixed weight $k$, the only additional part of Z used for \eqref{eq:mainplus} is
\[
 \frac{\zeta(k-1)}{\pi^{k-1}}\notin\A.
\]
\end{theorem}

The theorem over $\overline{\mathbb Q}$ is equivalent to the collection of
statements over all number fields. Choose a basis of $M_k$ with rational
Fourier coefficients. Since the Fourier expansion determines a form, finitely
many coefficient functionals give an invertible matrix on this basis. Thus all
Fourier coefficients of any one form in $M_k^\infty(\overline{\mathbb Q})$ lie
in a single number field. If the periods in question are algebraic, we may
enlarge that field to contain them as well.

\subsection{Outline of the proof}

Let $P$ be the matrix of the comparison map from de Rham to Betti cohomology
after the Tate twist. Suppose that $L(P)=a$, where $L$ is a linear form over
$\overline{\mathbb Q}$ and $a$ is algebraic. For nonzero cuspidal cohomology
the weight after twisting is $1-k\ne0$, so the connected algebraic monodromy
group contains $2I$. Hypothesis O applied to the polynomial $L-a$ gives
\[
 a=L(2P)=2L(P)=2a.
\]
Thus $a=0$.

Let $f\in S_k^\infty(\overline{\mathbb Q})$. Each coordinate of either
projection of its class is a linear form over $\overline{\mathbb Q}$ in the
entries of $P$. Suppose that the periods of one parity are algebraic. By
Section~\ref{sec:parity}, the corresponding projection has algebraic Betti
coordinates and hence vanishes. Real Frobenius, the involution induced by
complex conjugation, interchanges the two Hodge summands. Thus each projection
is injective on the summand containing the class of $f$, so $f=0$.

In the even case the class determines $r_f^+$ only modulo $\mathbb
C\cdot(X^n-Y^n)$. The even period polynomial of the Eisenstein series with
constant term $1$ is a multiple of $X^n-Y^n$. Passing to the quotient therefore
lets us apply the cuspidal assertion to the cuspidal part of any modular form
whose Fourier coefficients and even periods are algebraic. Hypothesis Z then
rules out a nonzero Eisenstein part.

\section{Algebraic linear combinations of periods}
\label{sec:periodinput}

\subsection{Period matrices and algebraic coordinates}

We use the term ``compatibly presented system'' as in \cite[\S\S5.3 and
8.1]{OAIorbit}. In our application we take a direct summand of the cohomology
of a smooth projective variety and then a Tate twist. The projector preserves
the Betti Hodge structure, acts by a map defined over the base field on de Rham
cohomology and commutes with the Galois action on $2$-adic cohomology. The
comparison maps identify the three projectors. Let $U$ be a compatibly
presented system over a number field $K\subset\overline{\mathbb
Q}\subset\mathbb C$. Write $U_{\mathrm B}$ and $U_{\mathrm{dR}}$ for its Betti
and de Rham realizations over $\mathbb Q$ and $K$, respectively. In
\cite[Theorem~7.3]{OAIorbit} the comparison map is
\[
 c_U:U_{\mathrm B}\otimes_{\mathbb Q}\mathbb C
     \longrightarrow
     U_{\mathrm{dR}}\otimes_K\mathbb C.
\]
We write $P_U$ for the inverse comparison map.
\begin{equation}\label{eq:comparison}
 P_U=c_U^{-1}:
 U_{\mathrm{dR}}\otimes_K\mathbb C
 \longrightarrow
 U_{\mathrm B}\otimes_{\mathbb Q}\mathbb C.
\end{equation}

In a $K$-basis of $U_{\mathrm{dR}}$ and a $\mathbb Q$-basis of $U_{\mathrm B}$,
the columns of $P_U$ are the Betti coordinates of the images of the de Rham
basis vectors.
A vector in
$U_{\mathrm B}\otimes_{\mathbb Q}\mathbb C$ has algebraic Betti
coordinates if it belongs to
$U_{\mathrm B}\otimes_{\mathbb Q}\overline{\mathbb Q}$.
This condition is independent of the rational basis.

\subsection{Affine-linear relations along the arithmetic orbit}

The assertion that the connected algebraic monodromy group is defined over
$\mathbb Q$ is part of hypothesis O.

\begin{assumption}[Affine-linear relations among periods, O]
\label{ass:orbit}
The Betti--\'etale comparison identifies the $2$-adic realization of
$U$ with $U_{\mathrm B}\otimes_{\mathbb Q}\mathbb Q_2$. In this
identification, the identity component of the Zariski closure of the
Galois image is
\[
 G_U\otimes_{\mathbb Q}\mathbb Q_2
\]
for an algebraic subgroup
$G_U\subseteq\mathrm{GL}(U_{\mathrm B})$ defined over $\mathbb Q$.
In the bases fixed above, every affine-linear polynomial $F$ in the matrix
entries with coefficients in $\overline{\mathbb Q}$ satisfies
\begin{equation}\label{eq:orbit}
 F(P_U)=0
 \quad\Longrightarrow\quad
 F(gP_U)=0
 \qquad(g\in G_U(\mathbb C)).
\end{equation}
\end{assumption}

Theorem~7.3 of \cite{OAIorbit} asserts both the descent of the group to
$\mathbb Q$ and the implication in \eqref{eq:orbit} for all polynomials. We use
the latter only for $F=L-a$, where $L$ is linear and $a\in\overline{\mathbb
Q}$. Thus if $L(P_U)=a$, then $L(gP_U)=a$ for every $g\in G_U(\mathbb C)$. The
complex points used here are those of the group defined over $\mathbb Q$. No
choice of a complex matrix representing an individual $2$-adic Galois element
is involved.

\subsection{Purity and scalar matrices}

We recall why a nonzero weight gives scalar matrices in the connected algebraic
monodromy group. For a related argument with Frobenius tori, see the proof of
Lemma~2.2.10 in Tang and Zou \cite{TangZou}.

\begin{lemma}[Scalar matrices in the identity component]\label{lem:scalars}
Let $V$ be a nonzero finite-dimensional $\mathbb Q_\ell$-vector space and
$G\subseteq\mathrm{GL}(V)$ a closed algebraic subgroup. Suppose that the
eigenvalues $\alpha_1,\ldots,\alpha_d$ of some $g\in G(\mathbb Q_\ell)$ are
algebraic over $\mathbb Q$ and that, under one embedding of $\mathbb
Q(\alpha_1,\ldots,\alpha_d)$ into $\mathbb C$, they all have the same absolute
value $R\ne1$. Then $G^\circ$ contains the scalar torus $\mathbb G_m$ acting by
$t\mapsto tI$.
\end{lemma}

\begin{proof}
By Jordan decomposition in the algebraic group $G$, the semisimple part $s$ of
$g$ belongs to $G(\overline{\mathbb Q}_\ell)$. Choose a basis over
$\overline{\mathbb Q}_\ell$ in which
\[
 s=\operatorname{diag}(\alpha_1,\ldots,\alpha_d).
\]
Let $D$ be the Zariski closure of the cyclic group generated by $s$ in the diagonal torus. For $a_1,\ldots,a_d\in\mathbb Z$, the character
\[
 x_1^{a_1}\cdots x_d^{a_d}
\]
is trivial on $D$ precisely when
\[
 \alpha_1^{a_1}\cdots\alpha_d^{a_d}=1.
\]
Taking complex absolute values gives
\[
 R^{a_1+\cdots+a_d}=1.
\]
Since $R\ne1$, we have $a_1+\cdots+a_d=0$. Every scalar point $(t,\ldots,t)$ satisfies all these character relations, because
\[
 t^{a_1+\cdots+a_d}=1.
\]
These character relations cut out $D$. Indeed, in a Laurent polynomial
vanishing on all $s^m$ with $m\ge0$, group the monomials according to their
values at $s$. The Vandermonde matrix on the distinct values is invertible, so
the coefficients in each group sum to zero. Two monomials in the same group
have quotient a character trivial on $D$. The polynomial therefore vanishes at
every point satisfying all these relations. Hence $D$ contains the scalar
torus. This torus is connected and contains the identity, so it lies in
$G^\circ$. The inclusion descends to $\mathbb Q_\ell$ since both groups are
defined over $\mathbb Q_\ell$.
\end{proof}

At a good finite place $v$ of residue characteristic different from $\ell$, the
eigenvalues of geometric Frobenius on a representation pure of weight $w$ have
absolute value $q_v^{w/2}$, where $q_v$ is the size of the residue field. If
$w\ne0$, Lemma~\ref{lem:scalars} applies to the Zariski closure of the Galois
image. A Tate twist by $m$ changes the weight to $w-2m$.

\begin{proposition}\label{prop:pureperiod}
Let $U$ be a nonzero compatibly presented system, pure of nonzero weight, and assume O for $U$. If an $\A$-linear combination of the entries of $P_U$ is algebraic, then it is zero.
In particular, let $v\in U_{\mathrm{dR}}\otimes_K\overline{\mathbb Q}$ and
$p\in\operatorname{End}_{\mathbb Q}(U_{\mathrm B})$. If $pP_Uv$ has algebraic
Betti coordinates, then
\[
 pP_Uv=0.
\]
\end{proposition}

\begin{proof}
Apply Lemma~\ref{lem:scalars} to the Zariski closure of the $2$-adic Galois
image and to geometric Frobenius at a good place away from $2$. By O, the
identity component is the base change of $G_U$ to $\mathbb Q_2$. Thus $2I\in
G_U(\mathbb Q_2)$. Since the defining equations of $G_U$ and the entries of
$2I$ are rational, we obtain
\[
 2I\in G_U(\mathbb Q)\subseteq G_U(\mathbb C).
\]
Let $L$ be a linear form over $\overline{\mathbb Q}$ such that $a=L(P_U)$
belongs to $\overline{\mathbb Q}$. Applying O to $L-a$ with $g=2I$ gives
\[
 a=L(P_U)=L(2P_U)=2a.
\]
Hence $a=0$.

Each coordinate of $pP_Uv$ is a linear combination of the entries of $P_U$ with
coefficients in $\overline{\mathbb Q}$, so the first assertion applies to each
coordinate.
\end{proof}

\begin{remark}\label{rem:limits}
The period $1$ of $\mathbb Q(0)$ shows why we exclude weight zero. The proof of
Proposition~\ref{prop:pureperiod} gives no information about ratios of periods,
which are invariant under scalar multiplication.
\end{remark}

\subsection{Odd zeta values}

\begin{assumption}[Normalized odd-zeta transcendence, Z]\label{ass:zeta}
For every integer $m\ge1$,
\begin{equation}\label{eq:zetaweak}
 \frac{\zeta(2m+1)}{\pi^{2m+1}}\notin\A.
\end{equation}
\end{assumption}

The joint algebraic independence of $\pi,\zeta(3),\zeta(5),\ldots$ asserted in
\cite[Theorem~1.1]{OAIzeta} implies Z. For a fixed weight $k$ we need only the
case $m=(k-2)/2$.

\section{Cuspidal cohomology and the comparison map}
\label{sec:modularsystem}

We construct the cohomology group used in the proof and compute the image of a
cusp form under the comparison map.

Put $w=k-1=n+1$. Let $u\colon\mathcal E\to Y(1)$ be the universal elliptic
curve over the moduli stack of elliptic curves over $\mathbb Q$. Write $H_k$
for the Betti, de Rham and $2$-adic realizations of parabolic cohomology with
coefficients in the $n$th symmetric power of the first relative cohomology of
$u$. The Betti realization is
\begin{equation}\label{eq:Hk}
 (H_k)_{\mathrm B}
 =
 H^1_{\mathrm{par}}
 \bigl(Y(1),\operatorname{Sym}^nR^1u_*\mathbb Q\bigr).
\end{equation}
In each realization, parabolic cohomology is the image of compactly supported
cohomology in ordinary cohomology. On the de Rham side we take the $n$th
symmetric power of the first relative de Rham cohomology of $u$ with its
Gauss--Manin connection. On the $2$-adic side the coefficient sheaf is
$\operatorname{Sym}^n R^1u_*\mathbb Q_2$.

Choose $N\ge3$. The scheme $Y(N)$ of full level-$N$ structures, with all its
geometric components, is a finite \'etale cover of the stack $Y(1)$ with group
$\mathrm{GL}_2(\mathbb Z/N\mathbb Z)$. Pullback followed by trace is
multiplication by the degree of the cover. In the other order the composite is
the sum over the group. These identities hold with and without compact supports
and commute with the map between the two cohomology groups. Hence pullback
identifies \eqref{eq:Hk} with the invariant part of parabolic cohomology at
level $N$, and likewise in the other two realizations.

Let $W$ be Scholl's smooth projective compactification of the $n$-fold fibre
product of the universal elliptic curve over $Y(N)$. Scholl's projector is a
rational linear combination of pullbacks by automorphisms
\cite[\S1.1.2]{Scholl}. In Betti and $2$-adic cohomology, restriction to the
open fibre product identifies its image in $H^{n+1}(W)$ with parabolic
cohomology at level $N$ \cite[\S1.2.0, Theorem~1.2.1 and
\S\S1.3.3--1.3.4]{Scholl}.

To see the de Rham identification, apply the same restriction map. Inversion on
an elliptic curve acts by $-1$ on first cohomology and by $+1$ in degrees zero
and two. Scholl's projector takes the $-1$ eigenspace for inversion in each
factor. It therefore selects degree one in each factor in the relative
K\"unneth decomposition. Translations by torsion sections act trivially on
fibre cohomology. Permuting degree-one factors contributes the sign of the
permutation. Thus the alternating projector on the fibre product selects the
symmetric power of the first relative cohomology. Only relative degree $n$
remains, so the Leray spectral sequence identifies the projected cohomology in
degree $n+1$ on the open fibre product with the first cohomology of $Y(N)$ with
these coefficients.

Restriction, this identification and the map from compactly supported to
ordinary cohomology commute with Betti--de Rham comparison. After extension to
$\mathbb C$, Scholl's Betti result therefore gives injectivity of restriction
on the projected de Rham group and identifies its image with parabolic
cohomology. Both assertions descend to $\mathbb Q$.

A change of level structure permutes the torsion translations in Scholl's
projector and commutes with inversion and permutation of the factors. The
projector therefore commutes with the average over $\mathrm{GL}_2(\mathbb
Z/N\mathbb Z)$, as in \cite[\S4.2.0]{Scholl}. Their product is a rational
algebraic projector in all three realizations. Its image is $H_k$, with the
induced Hodge filtration. Indeed, the maps on Betti cohomology are morphisms of
mixed Hodge structures and hence are strict for the Hodge filtration.

As a direct summand of $H^w(W)$, $H_k$ is pure of weight $w$. At a good place
$v$ away from $2$, Deligne's theorem \cite{Deligne} gives absolute value
$q_v^{w/2}$ for the eigenvalues of geometric Frobenius. By
\cite[Theorem~5]{Fonseca} the only possible Hodge types are
\begin{equation}\label{eq:types}
 (w,0)\quad\text{and}\quad(0,w).
\end{equation}

\subsection{Fourier coefficients and the de Rham vector}\label{sec:dR}

Let $F^w$ denote the $w$th step of the Hodge filtration. By \cite[Theorem~5 and
\S6]{Fonseca}, the map $f\mapsto[f]$ identifies $S_k^\infty(\overline{\mathbb
Q})$ with $F^w(H_k)_{\mathrm{dR}}\otimes_{\mathbb Q}\overline{\mathbb Q}$. In
particular, $[f]$ has algebraic de Rham coordinates. The image of this subspace
under $P_{H_k}$ spans the Hodge summand of type $(w,0)$ over $\mathbb C$.

\subsection{The comparison formula and the common Tate twist}\label{sec:comparison}

Let $V_n=\mathbb Q[X,Y]_n$ be the space of homogeneous polynomials of degree
$n$. For $h\in V_n$ and
$\gamma=\left(\begin{smallmatrix}a&b\\c&d\end{smallmatrix}\right)\in\mathrm{GL}_2(\mathbb
Z)$, put
\[
 (h|\gamma)(X,Y)=h(aX+bY,cX+dY).
\]
Restrict this right action to $\Gamma$ to identify $(H_k)_{\mathrm B}$ with
$H^1_{\mathrm{par}}(\Gamma,V_n)$ as in \cite[\S6, (24) and Remark~9]{Fonseca}.
We use the convention
\[
 c(\gamma\delta)=c(\gamma)|\delta+c(\delta),
 \qquad
 b_v(\gamma)=v|\gamma-v.
\]
Fix $\tau_0$ in the upper half-plane. With level $1$ and coefficient degree $n$
in \cite[\S6, (26)]{Fonseca}, the class $P_{H_k}[f]$ is represented by the
cocycle
\begin{equation}\label{eq:Fonseca}
 \gamma\longmapsto(2\pi i)^w
 \int_{\gamma^{-1}\tau_0}^{\tau_0}
 f(\tau)(X-\tau Y)^n\,d\tau.
\end{equation}
The factor $(2\pi i)^w$ is independent of the period index. Put
\begin{equation}\label{eq:Uk}
 U_k=H_k(w).
\end{equation}
We use the standard generators of the Betti and de Rham realizations of
$\mathbb Q(w)$ to identify the underlying vector spaces before and after the
twist. In these bases $P_{\mathbb Q(w)}$ is multiplication by $(2\pi i)^{-w}$
\cite[Example~3]{Fonseca}. Hence $P_{U_k}$ sends the de Rham vector
corresponding to $[f]$ to the class of the integral in \eqref{eq:Fonseca}
without its prefactor. The weight is
\[
 \operatorname{wt}(U_k)=w-2w=-w\ne0.
\]
If $S_k\ne0$, then $U_k\ne0$ and Proposition~\ref{prop:pureperiod} applies
under O. The exponent $j+1$ in \eqref{eq:mellin} comes from the Mellin integral
of $z^jf(z)$. The Tate twist is $w=k-1$ for every $j$.

\section{Period cocycles, parity and the coboundary line}
\label{sec:parity}

Let
\[
 S=\begin{pmatrix}0&-1\\1&0\end{pmatrix},\qquad
 T=\begin{pmatrix}1&1\\0&1\end{pmatrix},\qquad
 \eta=\begin{pmatrix}1&0\\0&-1\end{pmatrix}.
\]
For $f\in S_k$, denote by $c_{f,\tau_0}$ the cocycle in \eqref{eq:Fonseca} with
the factor $(2\pi i)^w$ omitted. Since $f$ vanishes at the cusps, the integrals
also converge for the base point $i\infty$. Denote this cocycle by $c_f$, and
put
\[
 v=\int_{i\infty}^{\tau_0}f(z)(X-zY)^n\,dz.
\]
On the path from $\gamma^{-1}i\infty$ to $\gamma^{-1}\tau_0$, the substitution
$z=\gamma^{-1}t$ and the transformation law of $f$ give the integral
$v|\gamma$. Splitting the path at $\gamma^{-1}\tau_0$ and $\tau_0$ therefore
gives
\[
 c_f(\gamma)-c_{f,\tau_0}(\gamma)=v|\gamma-v=b_v(\gamma).
\]
Thus the two cocycles represent the same class. Since $T$ fixes $\infty$ and
$S^{-1}\infty=0$, we have
\begin{equation}\label{eq:ST}
 c_f(T)=0,\qquad c_f(S)=r_f(X,Y).
\end{equation}
For Eisenstein series we use the regularized even periods of
Section~\ref{sec:statement}, computed in Section~\ref{sec:eisenstein}.

\subsection{Real Frobenius and parity}\label{sec:realFrob}

On $(H_k)_{\mathrm B}$, real Frobenius is induced by the following involution
on cocycles \cite[\S6, immediately before Remark~9]{Fonseca}.
\begin{equation}\label{eq:iota}
 (\iota c)(\gamma)=c(\eta\gamma\eta^{-1})|\eta.
\end{equation}
Since $n$ is even, $-I$ acts trivially on $V_n$. For every cocycle $c$ we have
$0=c((-I)^2)=2c(-I)$, so $c(-S)=c(S)$. Also $c_f(T^{-1})=-c_f(T)|T^{-1}=0$.
Using $\eta S\eta^{-1}=-S$ and $\eta T\eta^{-1}=T^{-1}$ in \eqref{eq:iota}
together with \eqref{eq:ST}, we obtain
\begin{equation}\label{eq:parity}
 (\iota c_f)(T)=0,\qquad
 (\iota c_f)(S)=r_f(X,-Y).
\end{equation}
It follows that the cocycles
\[
 c_f^\pm=\frac{c_f\pm\iota c_f}{2}
\]
satisfy $c_f^\pm(T)=0$ and $c_f^\pm(S)=r_f^\pm$. Put $p_\pm=(I\pm\iota)/2$ on
Betti cohomology. Then $[c_f^\pm]=p_\pm[c_f]$. We keep these labels for parity
on $U_k$ under the identification of Section~\ref{sec:comparison}. Since $w$ is
odd, real Frobenius on $U_k$ is $-\iota$. Its eigenvalue on the image of $p_+$
is $-1$, and on the image of $p_-$ it is $+1$.

\subsection{The value at \texorpdfstring{$S$}{S} of a parabolic cocycle}

Since $S$ and $T$ generate $\Gamma$, a cocycle $c$ with $c(T)=0$ is uniquely
determined by $c(S)$. Suppose that $c$ and $c'$ represent the same class and
that $c(T)=c'(T)=0$. Then $c'-c=b_v$ with $v|T=v$. Thus $v(X+Y,Y)=v(X,Y)$. The
polynomial $v(X,1)$ is periodic and hence constant, so homogeneity gives
$v\in\mathbb C Y^n$. For $v=Y^n$ we obtain
\begin{equation}\label{eq:explicitboundary}
 b_{Y^n}(T)=0,\qquad
 b_{Y^n}(S)=X^n-Y^n.
\end{equation}
Conversely, adding any multiple of $b_{Y^n}$ preserves the value zero at $T$.
Thus for representatives with $c(T)=0$ the possible changes in $c(S)$ form
exactly the line
\begin{equation}\label{eq:boundaryline}
 \C\cdot(X^n-Y^n).
\end{equation}
Every parabolic class has such a representative. Indeed, if $c$ represents a
parabolic class, then $c$ agrees with some $b_v$ on the stabilizer of $\infty$.
Hence $c-b_v$ vanishes at $T$. For these representatives the odd part of $c(S)$
is independent of the choice, and the even part is determined modulo this line.
For a cusp form $f$, the integral defining $r_f$ specifies $r_f^+$ itself.

The line in \eqref{eq:boundaryline} is defined over $\mathbb Q$. We say that
the image of $r_f^+$ modulo this line is algebraic if some
$h\in\overline{\mathbb Q}[X,Y]_n$ satisfies $r_f^+-h\in\mathbb
C\cdot(X^n-Y^n)$.

\begin{lemma}[Betti coordinates of the two projections]\label{lem:algebraicclass}
Let $f\in S_k$. If $r_f^-$ has algebraic coefficients, then $p_-[c_f]$ has
algebraic Betti coordinates. If the image of $r_f^+$ modulo
\eqref{eq:boundaryline} is algebraic, then $p_+[c_f]$ has algebraic Betti
coordinates.
\end{lemma}

\begin{proof}
A cocycle is specified by its values on $S,T$ subject to the linear equations
obtained from a presentation of $\Gamma$. These equations and the coboundary
map are defined over $\mathbb Q$. If $c(T)=0$, then $c$ vanishes on the
stabilizer of $\infty$, generated by $T$ and $-I$, since $c(-I)=0$. There is
only one cusp, so $[c]$ is parabolic. Taking the subspace given by $c(T)=0$ and
then dividing by the coboundaries in it commutes with extension of scalars.
Hence algebraic values at $S,T$ for such a cocycle give algebraic Betti
coordinates for its class.

Apply this to $c_f^-$ in the odd case. In the even case write
$r_f^+-h=\beta(X^n-Y^n)$ with $h$ as above. By \eqref{eq:explicitboundary},
$c_f^+-\beta b_{Y^n}$ has values $h$ at $S$ and $0$ at $T$ and represents
$p_+[c_f]$.
\end{proof}

\subsection{The projections are injective on holomorphic classes}

The possible Hodge types of $U_k$ are $(0,-w)$ and $(-w,0)$. On Betti
cohomology real Frobenius is the pullback by the antiholomorphic map induced by
complex conjugation. Its complex-linear extension interchanges the two Hodge
summands. The Tate factor multiplies the action by $(-1)^w$ and shifts both
Hodge indices by $-w$.

\begin{lemma}[Injectivity of the parity projections]\label{lem:hodgeinjectivity}
Let $H=H^{a,b}\oplus H^{b,a}$ with $a\ne b$, and let $F$ be a complex-linear
involution interchanging the two summands. Both $(I+F)/2$ and $(I-F)/2$ are
injective on each summand.
\end{lemma}

\begin{proof}
Let $v\in H^{a,b}$. If $v\pm Fv=0$, then $v=\mp Fv$ belongs to both $H^{a,b}$ and $H^{b,a}$. Their intersection is zero, so $v=0$.
The same argument applies with $a$ and $b$ interchanged.
\end{proof}

\section{Periods of cusp forms}
\label{sec:cusp}

\begin{proposition}[Cuspidal case]\label{prop:cusp}
Assume O for $U_k$ whenever $U_k\ne0$. Let $f\in S_k^\infty(\overline{\mathbb
Q})$. If $r_f^-$ has algebraic coefficients or the image of $r_f^+$ modulo
\eqref{eq:boundaryline} is algebraic, then $f=0$.
\end{proposition}

\begin{proof}
The assertion is immediate if $S_k=0$. Otherwise let $v_f$ be the vector in
$(U_k)_{\mathrm{dR}}\otimes_{\mathbb Q}\overline{\mathbb Q}$ corresponding to
$[f]$ under the identification of Section~\ref{sec:comparison}. Combining
\eqref{eq:Fonseca} with the Tate twist and the change of base point in
Section~\ref{sec:parity} gives
\[
 P_{U_k}v_f=[c_f].
\]
Let $p=p_-$ in the odd case and $p=p_+$ in the even case. By
Lemma~\ref{lem:algebraicclass}, $p[c_f]$ has algebraic Betti coordinates.

In the chosen bases,
\begin{equation}\label{eq:corecoordinate}
 (p[c_f])_r=\sum_{i,j}p_{ri}(v_f)_j(P_{U_k})_{ij}.
\end{equation}
Here $p_{ri}\in\mathbb Q$ by Section~\ref{sec:realFrob} and
$(v_f)_j\in\overline{\mathbb Q}$ by Section~\ref{sec:dR}.
Proposition~\ref{prop:pureperiod} therefore gives $p[c_f]=0$.

The class $[c_f]$ lies in the summand of type $(0,-w)$, since $P_{H_k}[f]$ has
type $(w,0)$ before the twist. Lemma~\ref{lem:hodgeinjectivity} shows that $p$
is injective on this summand. Hence $[c_f]=0$. Since $P_{U_k}$ is an
isomorphism and $f\mapsto[f]$ is injective, we obtain $f=0$.
\end{proof}

This proves \eqref{eq:mainminus} and the cuspidal case of \eqref{eq:mainplus}
without decomposing $f$ into eigenforms. We use the quotient in
Proposition~\ref{prop:cusp} because it removes the Eisenstein term in
Section~\ref{sec:eisenstein}.

\subsection{Critical values of eigenforms}

The following consequence of Kohnen's conjecture for normalized eigenforms was
already noted by Martin and Royer \cite[\S16, Corollary~110]{MartinRoyer} and
by Gun, Murty and Rath \cite[\S1]{GMR}. Proposition~\ref{prop:cusp} gives it
under O alone.

\begin{corollary}\label{cor:critical}
Assume O for $U_k$, and let $f\in S_k$ be a normalized Hecke eigenform. For $0\le j\le k-2$, the value
\[
 \frac{L(f,j+1)}{\pi^{j+1}}
\]
is either zero or transcendental.
Let $\Delta\in S_{12}$ be the Ramanujan cusp form.
Under O for $U_{12}$, the numbers $L(\Delta,s)/\pi^s$ are transcendental for
$s=1,\ldots,11$.
\end{corollary}

\begin{proof}
The Hecke operators preserve the space of cusp forms with rational Fourier
coefficients. For each $m\ge1$, the eigenvalue of $T_m$ on $f$ is $a_m(f)$
since $f$ is normalized. Thus $a_m(f)$ is algebraic. If $r_j(f)$ were nonzero
and algebraic, the ratio $r_m(f)/r_j(f)$ would be algebraic for every $0\le
m\le n$ with $m\equiv j\pmod 2$ by Manin's theorem \cite[Remark~5.1]{GMR}. Thus
every period of that parity would be algebraic. Proposition~\ref{prop:cusp}
would then give $f=0$, contrary to $a_1(f)=1$. By \eqref{eq:mellin}, $r_j(f)$
and $L(f,j+1)/\pi^{j+1}$ differ by a nonzero algebraic factor.

Since $S_{12}=\mathbb C\Delta$ and $a_1(\Delta)=1$, $\Delta$ is a normalized
Hecke eigenform. Its product expansion
\[
 \Delta(z)=q\prod_{m\ge1}(1-q^m)^{24}
\]
shows that $\Delta(iy)>0$ for $y>0$. Therefore
\[
 i^{-j-1}r_j(\Delta)=\int_0^\infty\Delta(iy)y^j\,dy>0
\]
for every $0\le j\le10$. By \eqref{eq:mellin}, none of these eleven normalized values is zero.
\end{proof}

\section{The Eisenstein component and the full even-period assertion}
\label{sec:eisenstein}

We compute the even periods of the Eisenstein series with constant term $1$.
Let $B_k$ denote the $k$th Bernoulli number. Write
\begin{equation}\label{eq:E}
 E_k(z)=1-\frac{2k}{B_k}
 \sum_{a\ge1}\sigma_{k-1}(a)q^a,
\end{equation}
where
\[
 \sigma_{k-1}(a)=\sum_{d\mid a}d^{k-1}.
\]
For $\operatorname{Re}s>k$, writing $a=dm$ in the divisor sum gives the
following identity. It extends by meromorphic continuation.
\begin{equation}\label{eq:LE}
 L(E_k,s)=-\frac{2k}{B_k}\zeta(s)\zeta(s-k+1).
\end{equation}

\begin{lemma}[Even Eisenstein periods]\label{lem:Eperiod}
With the definition of Section~\ref{sec:statement}, the even period polynomial
of $E_k$ is
\begin{equation}\label{eq:Eperiod}
 r_{E_k}^+(X,Y)
 =\omega_{E,k}(X^n-Y^n),
 \qquad
 \omega_{E,k}
 =\frac{k(k-2)!}{B_k}
 \frac{\zeta(k-1)}{(2\pi i)^{k-1}}.
\end{equation}
\end{lemma}

\begin{proof}
For each even $j$ with $2\le j\le k-4$, the second zeta factor in \eqref{eq:LE}
at $s=j+1$ is
\[
 \zeta(j-k+2),
\]
which is a trivial zero because $j-k+2$ is a negative even integer. Hence every interior even coefficient vanishes.

At the upper endpoint $j=k-2$, equation~\eqref{eq:mellin} and
$\zeta(0)=-1/2$ give
\[
 r_{k-2}(E_k)
 =
 \frac{i^{k-1}(k-2)!}{(2\pi)^{k-1}}
 \frac{k}{B_k}\zeta(k-1)
 =
 -\omega_{E,k},
\]
where $i^{k-1}=-i^{-(k-1)}$ because $k-1$ is odd.

At the lower endpoint $s=1$, the simple pole of $\zeta(s)$, with
residue $1$, cancels the simple zero of $\zeta(s-k+1)$. Hence
\[
 L(E_k,1)
 =
 -\frac{2k}{B_k}\zeta'(2-k).
\]
Put $h=(k-2)/2$. In the functional equation
\[
 \zeta(s)=2^s\pi^{s-1}\sin(\pi s/2)\Gamma(1-s)\zeta(1-s),
\]
only the sine factor vanishes at $s=-2h$. Its derivative there is
$(-1)^h\pi/2$, so
\[
 \zeta'(-2h)
 =
 \frac{(-1)^h(2h)!}{2(2\pi)^{2h}}\zeta(2h+1).
\]
Multiplying $L(E_k,1)$ by $i/(2\pi)$ as in \eqref{eq:mellin} and using
$-i(-1)^h=i^{-(2h+1)}$, we obtain
\[
 r_0(E_k)=\omega_{E,k}.
\]
In $r_{E_k}^+$ only the terms with $j=0$ and $j=n$ remain. They are
$r_0(E_k)X^n$ and $r_n(E_k)Y^n$, respectively. This proves \eqref{eq:Eperiod}.
\end{proof}

For example, $B_4=-1/30$, so \eqref{eq:Eperiod} gives
\[
 r_{E_4}^+(X,Y)
 =-\frac{30i\zeta(3)}{\pi^3}(X^2-Y^2).
\]

\begin{proof}[Proof of Theorem~\ref{thm:main}]
Proposition~\ref{prop:cusp} proves the odd-period assertion and the
even-period assertion for cusp forms. Let
\[
 f\in M_k^\infty(\overline{\mathbb Q}),
 \qquad
 r_f^+\in\overline{\mathbb Q}[X,Y].
\]

The series $E_k$ has rational Fourier coefficients and constant term $1$. Since
$\Gamma$ has only one cusp, subtracting $a_0(f)E_k$ from $f$ gives a cusp form.
Thus
\[
 f=aE_k+g,
 \qquad
 a=a_0(f)\in\overline{\mathbb Q},
 \qquad
 g\in S_k^\infty(\overline{\mathbb Q}).
\]
By linearity and \eqref{eq:Eperiod},
\[
 r_f^+-r_g^+=a\omega_{E,k}(X^n-Y^n).
\]
Thus $r_f^+$ itself is a representative with algebraic coefficients of the
image of $r_g^+$ modulo \eqref{eq:boundaryline}. Proposition~\ref{prop:cusp}
gives $g=0$.

Thus $f=aE_k$, and Lemma~\ref{lem:Eperiod} gives
\[
 r_f^+
 =
 a\omega_{E,k}(X^n-Y^n).
\]
Since $k(k-2)!/(B_k(2i)^{k-1})$ is a nonzero algebraic number, Z with
$m=(k-2)/2$ implies that $\omega_{E,k}$ is transcendental. The coefficient of
$X^n$ in $r_f^+$ is $a\omega_{E,k}$. As this coefficient and $a$ are algebraic,
$a=0$. Hence $f=0$.
\end{proof}

\section*{Acknowledgement}
The author used ChatGPT to assist with literature searches, proof development,
symbolic calculations, and preparation of the manuscript.
The author takes responsibility for its mathematical content and references.

\end{document}